\documentclass[11pt,a4paper]{amsart}
\usepackage{amsmath,amssymb,booktabs,array,geometry}

\usepackage{graphicx}
\usepackage[T1]{fontenc}
\usepackage{lmodern}
\usepackage{xcolor}
\usepackage{listings}
\usepackage{needspace}

\definecolor{LeanCodeBackground}{HTML}{EBEBEB}
\definecolor{LeanCodeText}{HTML}{202124}
\definecolor{LeanCodeKeyword}{HTML}{96342E}
\definecolor{LeanCodeType}{HTML}{2E6543}
\definecolor{LeanCodeSymbol}{HTML}{294981}
\definecolor{LeanCodeComment}{HTML}{555B61}
\definecolor{LeanCodeNumber}{HTML}{4B4D51}

\newsavebox{\LeanGlyphBox}
\newlength{\LeanGlyphWidth}
\newcommand{\LeanGlyph}[1]{%
  \settowidth{\LeanGlyphWidth}{\ttfamily 0}%
  \sbox{\LeanGlyphBox}{\ensuremath{#1}}%
  \makebox[\LeanGlyphWidth][c]{%
    \ifdim\wd\LeanGlyphBox>\LeanGlyphWidth
      \resizebox{\LeanGlyphWidth}{!}{\usebox{\LeanGlyphBox}}%
    \else
      \usebox{\LeanGlyphBox}%
    \fi
  }%
}

\lstdefinelanguage{LeanFour}{
  sensitive=true,
  morekeywords={import,namespace,end,section,variable,variables,private,protected,
    theorem,lemma,def,structure,class,inductive,instance,where,abbrev,open,scoped,
    by,let,have,show,fun,forall,match,with,if,then,else,do,in,calc,exact,
    intro,apply,rw,simp,simpa,change,unfold,obtain,cases,induction,constructor,
    rfl,ring,omega,subst,rcases,by_cases,using,at,generalizing},
  morekeywords=[2]{Type,Prop,Nat,Int,Field,CharZero,CommRing,Algebra,Function,
    Injective,List,Finset,AddCommGroup,EulerData},
  morecomment=[l]{--},
  morecomment=[n]{/-}{-/},
  morestring=[b]"
}

\lstdefinestyle{lean-paper}{
  language=LeanFour,
  basicstyle=\scriptsize\ttfamily\color{LeanCodeText},
  keywordstyle=\color{LeanCodeKeyword},
  keywordstyle=[2]\color{LeanCodeType},
  commentstyle=\color{LeanCodeComment},
  stringstyle=\color{LeanCodeType},
  backgroundcolor=\color{LeanCodeBackground},
  numberstyle=\scriptsize\ttfamily\color{LeanCodeNumber},
  numbers=left,
  numbersep=8pt,
  firstnumber=1,
  numberblanklines=true,
  xleftmargin=18pt,
  xrightmargin=4pt,
  framexleftmargin=4pt,
  framexrightmargin=4pt,
  aboveskip=4pt,
  belowskip=6pt,
  columns=fullflexible,
  keepspaces=true,
  showspaces=false,
  showstringspaces=false,
  showtabs=false,
  upquote=true,
  breaklines=false,
  literate=
    {·}{{\LeanGlyph{\cdot}}}1
    {¹}{{\LeanGlyph{{}^1}}}1
    {×}{{\textcolor{LeanCodeSymbol}{\LeanGlyph{\times}}}}1
    {ι}{{\LeanGlyph{\iota}}}1
    {•}{{\LeanGlyph{\bullet}}}1
    {⁻}{{\LeanGlyph{{}^-}}}1
    {₀}{{\LeanGlyph{{}_0}}}1
    {ₗ}{{\LeanGlyph{{}_{\mathrm l}}}}1
    {ℕ}{{\textcolor{LeanCodeType}{\LeanGlyph{\mathbb N}}}}1
    {←}{{\textcolor{LeanCodeSymbol}{\LeanGlyph{\leftarrow}}}}1
    {→}{{\textcolor{LeanCodeSymbol}{\LeanGlyph{\rightarrow}}}}1
    {↔}{{\textcolor{LeanCodeSymbol}{\LeanGlyph{\leftrightarrow}}}}1
    {∀}{{\textcolor{LeanCodeSymbol}{\LeanGlyph{\forall}}}}1
    {∃}{{\textcolor{LeanCodeSymbol}{\LeanGlyph{\exists}}}}1
    {∈}{{\textcolor{LeanCodeSymbol}{\LeanGlyph{\in}}}}1
    {∑}{{\textcolor{LeanCodeSymbol}{\LeanGlyph{\sum}}}}1
    {∧}{{\textcolor{LeanCodeSymbol}{\LeanGlyph{\wedge}}}}1
    {≃}{{\textcolor{LeanCodeSymbol}{\LeanGlyph{\simeq}}}}1
    {≠}{{\textcolor{LeanCodeSymbol}{\LeanGlyph{\ne}}}}1
    {⟨}{{\LeanGlyph{\langle}}}1
    {⟩}{{\LeanGlyph{\rangle}}}1
    {:=}{{\textcolor{LeanCodeSymbol}{:=}}}2
    {=>}{{\textcolor{LeanCodeSymbol}{=>}}}2
}

\lstnewenvironment{LeanCode}[1][]
  {\lstset{style=lean-paper,#1}}{}
\newcounter{leanlisting}
\newcommand{\LeanListing}[2]{%
  \par\Needspace{5\baselineskip}\medskip\refstepcounter{leanlisting}\label{#1}%
  \noindent\textbf{Listing \theleanlisting.} #2\par\nobreak
}

\usepackage[hidelinks]{hyperref}
\newtheorem{theorem}{Theorem}[section]

\newtheorem{corollary}[theorem]{Corollary}
\theoremstyle{definition}
\newtheorem{example}[theorem]{Example}

\newcommand{\NN}{\mathbb N}
\newcommand{\ZZ}{\mathbb Z}
\newcommand{\CC}{\mathbb C}
\newcommand{\OO}{\mathcal O}
\DeclareMathOperator{\Proj}{Proj}
\DeclareMathOperator{\Spec}{Spec}
\DeclareMathOperator{\Sym}{Sym}

\title{The Euler Bracket and \texorpdfstring{$\Proj$}{Proj}}
\author{Geoffrey Mboya}
\address{Department of Mathematics, Maseno University, Kenya}
\hypersetup{pdftitle={The Euler Bracket and Proj},pdfauthor={Geoffrey Mboya}}

\begin{document}
\begin{abstract}
The Euler bracket of a graded commutative algebra gives products in unequal degrees. We recover equal-degree products by cancellation against a lifted homogeneous element whose image is regular. For a standard graded algebra $R$, this identifies the functor of marked bracket quotients onto symmetric algebras of line bundles with the functor of points of $\Proj R$, including over nonreduced bases. Stable kernels describe the fixed scheme of a graded automorphism. Normalized iterated brackets also test homogeneous relations in bounded degree. The accompanying Lean~4 package verifies the coefficient identities for the bracket, its regular twists, multiplication recovery and weighted-word evaluation. We give the chart proof of the $\Proj$ identification in the text.
\end{abstract}

\maketitle

\section{Introduction}

\noindent
The section rings of the Gross--Ruan threefolds illustrate what a
graded bracket can recover. For the scroll models of
Mboya--Szendr\H{o}i \cite{MS}, the section-ring paper \cite{EulerPaper}
recovers distinct quadratic ideals on corresponding ample rays
with identical section characters. Here we study the coefficient
identities behind that calculation and ask which projective
points can be read from the bracket.

\noindent
If $E$ is the Euler derivation, the coefficient bracket of
$xE$ and $yE$ is $(j-i)xy$ for $x,y$ of heights $i,j$.
Multiplication by an auxiliary element moves equal-height products
into unequal heights. Theorem~\ref{thm:recovery} uses regularity of
the image of that element to recover multiplication. In a line
quotient the target is locally a polynomial ring in one variable.
Powers of that variable are regular over any base ring, so the
argument applies to families over nonreduced schemes.

\noindent
The resulting quotient functor is represented by $\Proj R$
(Theorem~\ref{thm:point}). Its proof uses the degree-zero
localization charts that Zhang formalizes in Lean \cite{Zhang}.
The fixed scheme and the scalar carried by a framed Hom-point
follow from the same quotient description.
Section~\ref{sec:relations} treats homogeneous equations and
Section~\ref{sec:lean} identifies the algebraic steps verified
by the Lean package \cite{HomEulerCode}.

\section*{Acknowledgements}
This research was supported by the UNESCO-TWAS Seed Grant for New
African Principal Investigators (SG-NAPI), Agreement No.~3240349759.

\section{The coefficient algebra}\label{sec:algebra}

Fix a characteristic-zero field $k$. Let $R$ be a commutative
$k$-algebra. Suppose it is graded by an additive commutative
monoid $P$ and equipped with an additive height
$h:P\to\NN$. We assume all nonzero supported degrees have positive
height. In this section the height-zero piece is either $k$,
or a specified $k$-algebra $B$ contained in $R$ as the
height-zero part. Every element of $R$ is a finite sum of
homogeneous elements. The linear map $E_R$ which acts on
$R_p$ by $h(p)$ is a derivation, since the height is additive.
On coefficients put
\[
 b_R(x,y)=xE_R(y)-yE_R(x).
\]
The commutator of $xE_R$ and $yE_R$ is $b_R(x,y)E_R$.
The coefficient bracket is skew and satisfies Jacobi directly
by the Leibniz rule and commutativity, even when
$R\to\operatorname{Der}_k(R)$ has a kernel. Whenever a
positive-height element is regular, evaluation of a derivation
on that element shows the coefficient map is injective.
We therefore use the coefficient algebra as the primary
formal object. This choice permits the use of nonreduced
test bases without changing the bracket formula.

If $x,y$ have heights $i,j$, respectively, then
\begin{equation}\label{eq:weight}
 b_R(x,y)=(j-i)xy.
\end{equation}
The bracket with $1$ is $E_R$, which recovers the height
from a map preserving $1$. The height may identify several
monoid degrees. A supplied grading, or a compatible
automorphism distinguishing the homogeneous degrees, remains
part of the multigraded theorem. For example a character of
$\ZZ^r$ with independent prime weights separates degrees over
$\CC$. It is only used to identify the grading; the proof
of multiplication uses \eqref{eq:weight} and regularity.

\subsection{Regular Hom twists}

If $\sigma$ preserves $b_R$ and is invertible, put
$b_{R,\sigma}=\sigma\circ b_R$. For instance a graded algebra
automorphism commutes with $E_R$ and preserves $b_R$.
For any such $\sigma$,
\[
 \sum_{\mathrm{cyc}} b_{R,\sigma}
 (\sigma x,b_{R,\sigma}(y,z))
 =\sigma^2\left(\sum_{\mathrm{cyc}}b_R(x,b_R(y,z))\right)=0 .
\]
Conversely an invertible multiplicative Hom bracket
untwists to an ordinary Lie bracket by $\sigma^{-1}$.
The same identity, applied to the untwisted operation, proves
Jacobi. A linear map preserving the twisted brackets and
commuting with the structure maps preserves the untwisted ones.
This is the regular case of Yau twisting \cite{Yau}.

\subsection{Multiplication from a lifted regular element}

For a nonnegative height $m$, write $R[m]$ for the sum of the
pieces of height $m$. Take a second graded algebra $S$ with
the same height convention and height-zero part $B$.
A marked bracket map will mean a $B$-linear map $F:R\to S$
preserving $1$ and the coefficient brackets. Such a map
preserves heights: it intertwines $b(1,-)=E$, and distinct
nonnegative integers differ by a unit in every $k$-algebra.
If the full monoid grading is required, its preservation
is an additional condition.

\begin{theorem}[Multiplication recovery]\label{thm:recovery}
For each $m>0$ with $R[m]\ne0$, suppose there exists
$u_m\in R[3m]$ such that multiplication by $F(u_m)$ on $S$
is injective. Then a marked bracket map $F:R\to S$ is a
$B$-algebra homomorphism.
The same conclusion holds for a marked map of regular
Hom twists commuting with the structure maps.
\end{theorem}
\begin{proof}
Untwist in the Hom case. For $x\in R[i]$, $y\in R[j]$ and
$i\ne j$, preservation of the bracket and cancellation of
$j-i$ in \eqref{eq:weight} gives $F(xy)=F(x)F(y)$.
If $i=j=m>0$, take $u=u_m$. The expressions
$(xy)u$ and $x(yu)$ agree. Every product used to compare
them, treating $xy$ as one factor on the left, has
different heights: $2m$ and $3m$, $m$ and $3m$, or $m$
and $4m$. Consequently
\[
 F(xy)F(u)=F((xy)u)=F(x(yu))=F(x)F(y)F(u).
\]
Injectivity of multiplication by $F(u)$ gives the result.
For height zero it follows from $B$-linearity and preservation
of $1$. Extending over finite sums proves the theorem.
\end{proof}

\begin{corollary}\label{cor:domains}
A height-preserving unital bracket isomorphism between
positively graded domains with degree-zero part $k$ is induced
by a unique graded ring isomorphism for the height grading.
It preserves a finer grading whenever it preserves the
specified degree data.
\end{corollary}
\begin{proof}
For each supported height $m>0$, choose a nonzero
$x\in R[m]$ and take $u=x^3$. The domain and injectivity
hypotheses imply $F(u)\ne0$, so $F(u)$ is regular in $S$.
Theorem~\ref{thm:recovery} applies to the isomorphism.
\end{proof}

A marked map with no lifted regular element can lose
multiplication. For example let $R=S=k[z]$, with $z$ of
degree one. Define $F(1)=1$, $F(z)=z$ and $F(z^n)=0$
for $n\ge2$. Brackets with $1$ preserve the grading and
the image of every positive-height bracket is zero.
Thus $F$ preserves the bracket, while $F(z^2)\ne F(z)^2$.
In a formalisation, there must either be an injectivity
hypothesis as in Corollary~\ref{cor:domains}, or a way to
produce a regular element in the image in each required
height. The point quotient theorem supplies the latter.

\section{Point quotients and the projective spectrum}\label{sec:point}

Let $R$ be a finitely generated standard graded $k$-algebra
with $R_0=k$. No domain hypothesis on $R$ is needed in this
section. On a test $k$-scheme $T$, put
$\mathcal R_T=\OO_T\otimes_k R$. For a line bundle $L$ on $T$,
let $\Sym L=\bigoplus_{m\ge0}L^{\otimes m}$, with its usual
multiplication. Use the ordinary coefficient brackets of
Section~\ref{sec:algebra}. A point quotient consists of a line
bundle $L$ and a surjective morphism
\[
 F:\mathcal R_T\longrightarrow\Sym L
\]
of sheaves of $\OO_T$-modules that preserves $1$ and the
bracket. An isomorphism of quotients is induced by an
isomorphism of their line bundles intertwining the maps.
Equivalently we may fix $q\in k^\times$ and use the regular
twists by $q^m$ on both sides, with morphisms commuting with
the structure maps. This includes $q=1$.

\begin{theorem}[Point quotient functor]\label{thm:point}
Isomorphism classes of point quotients on $T$ are naturally
in bijection with $\operatorname{Hom}_k(T,\Proj R)$.
For a graded automorphism $\sigma$ of $R$, the subfunctor
defined by stability of the quotient kernel under $\sigma$
is the fixed scheme of the projective automorphism.
\end{theorem}

\begin{proof}
The marked map preserves degree because the ordinary bracket
with $1$ is the degree operator. In the Hom case first
untwist. It suffices to check multiplication at each stalk.
A local generator $z$ of $L$ gives the ring $\OO_{T,t}[z]$.
In every degree $3m$ the element $z^{3m}$ admits a homogeneous
lift, since the map is surjective and degree preserving.
Multiplication by $z^{3m}$ is injective over the arbitrary
coefficient ring $\OO_{T,t}$. Applying Theorem~\ref{thm:recovery}
at the stalk makes $F$ an algebra map. Conversely every
graded unital algebra quotient of this form preserves the
bracket and commutes with the scalar twists. This passage
commutes with pullback, since the examples are now quotients
of graded algebras and tensor product is right exact.

Choose degree-one generators $x_0,\ldots,x_N$ for $R$.
Giving a graded algebra quotient to $\Sym L$ is equivalent
to a surjection $R_1\otimes_k\OO_T\to L$ for which every
homogeneous relation evaluates to zero in the corresponding
tensor power. These are the usual line quotients describing
$\Proj R$ \cite{Stacks}. For a direct chart description,
work where the image of $x_i$ generates $L$. Then the quotient
gives a ring map $(R[x_i^{-1}])_0\to\OO_T$ by degree-zero
fractions, sending $x_j/x_i$ to the ratio of the two sections.
Conversely these ratios give the quotient with $x_i$
mapping to $1$ in the chosen trivialization. On overlaps
the transition is the invertible ratio for the two local
generators. These chart maps glue as the charts of $\Proj R$.

Composing the algebra quotient with $\sigma$ gives the
action of the induced projective automorphism on the
quotient functor (the inverse convention has the same
fixed scheme). Two surjective graded quotient maps have
the same kernel precisely when an isomorphism of the
quotient graded algebras identifies them. Such an isomorphism
is induced by its degree-one part, an isomorphism of
line bundles. The kernel condition is therefore the
equalizer condition on every test scheme, which describes
the fixed scheme.
\end{proof}

\begin{example}[A test with nilpotents]\label{ex:nil}
For $R=k[x_0,x_1]/(x_1^2)$ the chart $D_+(x_0)$ is
$\Spec k[v]/(v^2)$ with $v=x_1/x_0$. Over
$B=k[\varepsilon]/(\varepsilon^2)$ take
$x_0\mapsto z$, $x_1\mapsto\varepsilon z$.
The associated marked bracket quotient detects the
nonzero infinitesimal value of $v$. Its target is
$B[z]$, where $z^{3m}$ is regular even though $B$ is
nonreduced. This example exercises both the relation
test and the cancellation hypothesis.
\end{example}

\subsection{The linearization kept by a Hom-point object}

The scalar $q^m$ used to read the quotient bracket can be
chosen independently of $\sigma$. On a $\sigma$-fixed point
quotient, $\sigma$ induces a graded automorphism $\bar\sigma$
of $\Sym L$. With the degree-zero generator fixed, the
ordinary cyclic module is $P=\Sym L$ via the quotient.
For a unit $c\in\Gamma(T,\OO_T^\times)$ put
$\beta=c\bar\sigma$. Then
$\beta(pa)=\beta(p)\sigma(a)$, where the right action
uses the quotient. Giving the Hom action by
$p\star a=\beta(pa)$ produces the regular Yau-twisted
module. Conversely an invertible degree-preserving
semilinear map on this framed cyclic module is determined
by $\beta(1)=c$, so it has this form. In a trivialization
where the action on $L$ is $s$, the action on degree $m$
is $cs^m$. The framed Hom-point functor retains the unit $c$ in addition
to the fixed projective point.

\section{Certificates for homogeneous relations}\label{sec:relations}

Let $R$ be graded as in Section~\ref{sec:algebra}, and let
$A=k[X_1,\ldots,X_t]$ map to $R$ by $X_i\mapsto x_i$.
Assume the positive weights of the $x_i$ are at most $w$.
Choose a homogeneous $u$ of height $e>w$ which is regular
in $R$. For a word in the generators, start with $u$.
When $v$ is the current result, of height $b$, use
\[
 v\longmapsto (b-h(x_i))^{-1}b_R(x_i,v).
\]
Here $h(x_i)$ denotes the weight of $x_i$. At each
step the denominator is a nonzero integer, and the new
result is $x_i v$. By induction the result on a word
is its evaluated coefficient times $u$. The same is
true for any polynomial after linear extension.
The kernel on degree $n$ is therefore the degree-$n$
presentation ideal. Each evaluation uses heights only
through $n+e$. The Hom version starts by untwisting.

For a standard graded domain with nonzero degree one,
choose a nonzero degree-two element as $u$. The degree-$n$
relations are obtained from brackets through grade $n+2$.
This assertion concerns the evaluation of presented
equations, with generators and the grading fixed. A proof
that a proposed list generates the full homogeneous ideal
requires an independent algebraic argument.

\begin{example}[Scrolls and weighted hypersurfaces]\label{ex:scroll}
In the companion paper \cite{EulerPaper}, on the rays
$aL+A_i$ for $a\ge2$, the section rings of the Gross--Ruan
threefolds are generated in degree one. Their section
characters agree. The quadratic kernels recover the
rational normal scrolls of types $(a-1,a,a,a+1)$ and
$(a,a,a,a)$. The degree-four kernels modulo the scroll
ideal recover the relative quartic hypersurfaces.
The theorem just proved gives bracket bounds four and
six for these two tests, respectively. On the row rays
the weighted presentations instead have generator weights
$(1,1,1,1,2)$ and $(1,1,1,1,4)$ and relation degrees six
and eight. The same procedure with $e=3$ and $e=5$ gives
bounds nine and thirteen for the weighted relation tests.
The presentations and the identifications of the scroll
schemes are geometric inputs, with the notation of
Mboya--Szendr\H{o}i \cite{MS}.
\end{example}

\section{Lean interfaces}\label{sec:lean}

\subsection{Internal gradings and the coefficient interface}

Zhang works with an internal grading on the original ring
\cite{Zhang}. From mathlib's \texttt{GradedAlgebra} and
direct-sum decomposition \cite{MathlibGrading}, the Euler
operator is the sum of the homogeneous projections weighted
by height. Its Leibniz rule follows on homogeneous pairs from
additivity of height and extends by finite summation.
For a Cox ray one restricts the grading, and for a Veronese
ring one rescales the original Euler operator.

The package starts with \texttt{EulerData}, a linear operator
\texttt{op} satisfying Leibniz. The predicate
\texttt{HasWeight} is its eigenvector equation. This interface
lets the coefficient proofs use mathlib's linear maps directly.

\subsection{The reusable declarations}

\begin{center}
\begin{tabular}{@{}>{\raggedright\arraybackslash}p{.25\linewidth}>{\raggedright\arraybackslash}p{.68\linewidth}@{}}
\toprule
Lean module & Intended interface and mathematical use\\
\midrule
\texttt{Euler} (\ref{lst:euler}) & \texttt{bracket\_jacobi},
\texttt{bracket\_homogeneous} and closure of weights under
multiplication. The coefficients live in the original algebra.\\
\texttt{Twist} (\ref{lst:twist}) & Twisting, untwisting, and the cyclic identity
for an invertible additive bracket automorphism.
These identities are separate from any sheaf construction.\\
\texttt{Reconstruction} (\ref{lst:reconstruction}) & \texttt{map\_mul\_of\_equal\_weight}
uses injectivity of multiplication by the image of a lift.
\texttt{map\_mul\_of\_homogeneous\_sums} extends the coefficient
result assuming the separate weight-zero multiplication law.\\
\texttt{Equations} (\ref{lst:equations}) & \texttt{anchoredWord\_eq} rewrites
normalized successive brackets as an ordinary product
times the initial element. The finite sum lemma tests
evaluated equations by cancellation.\\
\texttt{Audit} (\ref{lst:audit}) & Commands to print the axiom dependencies of
the principal declarations after the package is built.\\
\bottomrule
\end{tabular}
\end{center}

The equal-weight lemma assumes a lift of weight $3m$ and
injectivity of multiplication by its image. Domains supply
injectivity in Corollary~\ref{cor:domains}, and polynomial
shifts supply it in Theorem~\ref{thm:point}. The assembly
lemma takes the height-zero multiplication law as an input.
Listing~\ref{lst:equal-weights} reproduces the equal-weight
step with the line numbers from Listing~\ref{lst:reconstruction}.

\LeanListing{lst:equal-weights}{Recovering a product in equal positive weights.}
\begin{LeanCode}[firstnumber=28]
theorem map_mul_of_equal_weight {m : ℕ} {x y u : A}
    (hbr : ∀ x y, F (D.bracket x y) = D'.bracket (F x) (F y))
    (hweight : ∀ {n : ℕ} {x : A}, D.HasWeight n x → D'.HasWeight n (F x))
    (hm : 0 < m)
    (hx : D.HasWeight m x) (hy : D.HasWeight m y)
    (hu : D.HasWeight (3 * m) u)
    (hcancel : Function.Injective (fun z : B => z * F u)) :
    F (x * y) = F x * F y := by
  have mul_ne {i j : ℕ} {v w : A}
      (hv : D.HasWeight i v) (hw : D.HasWeight j w) (hij : i ≠ j) :
      F (v * w) = F v * F w :=
    D.map_mul_of_ne_weight D' F hbr hv hw (hweight hv) (hweight hw) hij
  apply hcancel
  calc
    F (x * y) * F u = F ((x * y) * u) := (mul_ne (D.weight_mul hx hy) hu (by omega)).symm
    _ = F (x * (y * u)) := by rw [mul_assoc]
    _ = F x * F (y * u) := mul_ne hx (D.weight_mul hy hu) (by omega)
    _ = (F x * F y) * F u := by rw [mul_ne hy hu (by omega), mul_assoc]
\end{LeanCode}

\subsection{Attaching the scheme layer}

The scheme proof uses $(R[x_i^{-1}])_0$ and the ratios
$x_j/x_i$. In mathlib, the standard charts are documented as
\texttt{Proj.basicOpenIsoSpec} and \texttt{Proj.affineOpenCover}
\cite{MathlibProj}. To formalize Theorem~\ref{thm:point},
the line quotient must be identified with its fraction map,
the ratios must be shown independent of the local frame, and
the identifications must agree on overlaps and under base change.
The element $x_1/x_0$ in Example~\ref{ex:nil} tests the use of
the degree-zero part of the graded localization.

\section{Software and verification}\label{sec:verification}

\noindent
\textbf{Software (source code).}
\href{https://github.com/Geofmboya/hom-euler-lean/releases/tag/v0.1.0}
{HomEuler \texttt{v0.1.0-kemet}} (Git tag \texttt{v0.1.0})
\cite{HomEulerCode}.
The appendix reproduces the audited source files. A source
archive is supplied as ancillary material.

The project pins Lean and mathlib to \texttt{v4.19.0}, with
mathlib at commit \texttt{c44e0c8}. On Windows,
\texttt{lake build} succeeded. The command
\texttt{lake env lean HomEuler/Audit.lean} reported only
axioms from the set \texttt{propext}, \texttt{Classical.choice},
and \texttt{Quot.sound} for the eight declarations in
Listing~\ref{lst:audit}. The archive includes the audit transcript.

The verification covers the coefficient identities.
Theorem~\ref{thm:point} has a written scheme proof. The Lean
development would require the internal-grading and polynomial-shift
adapters, followed by the chart comparison. The weighted-word
lemmas verify evaluation after cancellation. The identification
with a polynomial presentation ideal, and the intrinsic Euler-line
and Veronese embedding theorems of \cite{EulerPaper}, have
written proofs.

\section*{AI Disclosure}
The companion preprint \emph{Euler Lie Algebras of Section Rings
and Their Hom Twists} \cite{EulerPaper} develops the intrinsic
Euler-line theorem, the Veronese embedding theorem, and the
scroll applications. For the present paper I used OpenAI Codex
to revise the exposition and help draft and debug the Lean~4
scripts for the coefficient bracket, regular twists, multiplication
recovery, and weighted relation tests. I ran the build and the
eight-declaration axiom audit reported in
Section~\ref{sec:verification}. The identification with $\Proj R$
is proved in the text. I take responsibility for the statements,
proofs, code, and final text.

\appendix
\section{Lean source listings}\label{app:lean-source}

The following listings reproduce the Lean files in the
companion archive verbatim. Each listing starts at line
one of its file. Listing~\ref{lst:audit} contains the
commands for the axiom audit. The build and audit status
is given in Section~\ref{sec:verification}.

\LeanListing{lst:euler}{\texttt{HomEuler/Euler.lean}}
\begin{LeanCode}
import Mathlib

/-! The coefficient calculation for Euler multiples. The underlying algebra
and derivation are separate from the input that records the grading. -/

namespace HomEuler

variable {k A : Type*} [Field k] [CommRing A] [Algebra k A]

structure EulerData (k A : Type*) [Field k] [CommRing A] [Algebra k A] where
  op : A →ₗ[k] A
  leibniz (x y : A) : op (x * y) = x * op y + y * op x

namespace EulerData

variable (D : EulerData k A)

def bracket (x y : A) : A := x * D.op y - y * D.op x

def HasWeight (n : ℕ) (x : A) : Prop := D.op x = (n : k) • x

theorem bracket_skew (x y : A) : D.bracket x y = -D.bracket y x := by
  unfold bracket
  ring

theorem bracket_jacobi (x y z : A) :
    D.bracket x (D.bracket y z) + D.bracket y (D.bracket z x) +
      D.bracket z (D.bracket x y) = 0 := by
  simp only [bracket, map_sub, D.leibniz]
  ring

theorem weight_mul {m n : ℕ} {x y : A}
    (hx : D.HasWeight m x) (hy : D.HasWeight n y) :
    D.HasWeight (m + n) (x * y) := by
  change D.op (x * y) = ((m + n : ℕ) : k) • (x * y)
  change D.op x = (m : k) • x at hx
  change D.op y = (n : k) • y at hy
  rw [D.leibniz, hx, hy, Nat.cast_add]
  simp only [Algebra.smul_def, map_add]
  ring

theorem bracket_homogeneous {m n : ℕ} {x y : A}
    (hx : D.HasWeight m x) (hy : D.HasWeight n y) :
    D.bracket x y = ((n : k) - (m : k)) • (x * y) := by
  change D.op x = (m : k) • x at hx
  change D.op y = (n : k) • y at hy
  unfold bracket
  rw [hx, hy]
  simp only [Algebra.smul_def, map_sub]
  ring

end EulerData
end HomEuler
\end{LeanCode}

\LeanListing{lst:twist}{\texttt{HomEuler/Twist.lean}}
\begin{LeanCode}
import HomEuler.Euler

/-! Twisting and untwisting at the level of the cyclic Jacobi identity. -/
namespace HomEuler

variable {V : Type*} [AddCommGroup V]

def twist (a : V ≃+ V) (b : V → V → V) (x y : V) : V := a (b x y)

def untwist (a : V ≃+ V) (b : V → V → V) (x y : V) : V := a.symm (b x y)

theorem untwist_twist (a : V ≃+ V) (b : V → V → V) (x y : V) :
    untwist a (twist a b) x y = b x y := by
  simp [untwist, twist]

theorem twist_untwist (a : V ≃+ V) (b : V → V → V) (x y : V) :
    twist a (untwist a b) x y = b x y := by
  simp [untwist, twist]

theorem twist_skew (a : V ≃+ V) (b : V → V → V)
    (hb : ∀ x y, b x y = -b y x) (x y : V) :
    twist a b x y = -twist a b y x := by
  unfold twist
  rw [hb x y, map_neg]

theorem twist_multiplicative (a : V ≃+ V) (b : V → V → V)
    (ha : ∀ x y, a (b x y) = b (a x) (a y)) (x y : V) :
    a (twist a b x y) = twist a b (a x) (a y) := by
  exact congrArg (fun v => a v) (ha x y)

theorem twist_jacobi (a : V ≃+ V) (b : V → V → V)
    (ha : ∀ x y, a (b x y) = b (a x) (a y))
    (x y z : V) :
    twist a b (a x) (twist a b y z) + twist a b (a y) (twist a b z x) +
        twist a b (a z) (twist a b x y) =
      a (a (b x (b y z) + b y (b z x) + b z (b x y))) := by
  have term (u v w : V) :
      twist a b (a u) (twist a b v w) = a (a (b u (b v w))) :=
    congrArg (fun v => a v) (ha u (b v w)).symm
  rw [term x y z, term y z x, term z x y]
  simp only [map_add]

theorem twist_homJacobi (a : V ≃+ V) (b : V → V → V)
    (ha : ∀ x y, a (b x y) = b (a x) (a y))
    (hj : ∀ x y z, b x (b y z) + b y (b z x) + b z (b x y) = 0)
    (x y z : V) :
    twist a b (a x) (twist a b y z) + twist a b (a y) (twist a b z x) +
        twist a b (a z) (twist a b x y) = 0 := by
  rw [twist_jacobi a b ha, hj x y z, map_zero, map_zero]

theorem untwist_multiplicative (a : V ≃+ V) (b : V → V → V)
    (ha : ∀ x y, a (b x y) = b (a x) (a y)) (x y : V) :
    a (untwist a b x y) = untwist a b (a x) (a y) := by
  simp only [untwist, AddEquiv.apply_symm_apply]
  rw [← ha x y, AddEquiv.symm_apply_apply]

theorem untwist_jacobi (a : V ≃+ V) (b : V → V → V)
    (ha : ∀ x y, a (b x y) = b (a x) (a y))
    (hj : ∀ x y z, b (a x) (b y z) + b (a y) (b z x) + b (a z) (b x y) = 0)
    (x y z : V) :
    untwist a b x (untwist a b y z) + untwist a b y (untwist a b z x) +
        untwist a b z (untwist a b x y) = 0 := by
  have h := twist_jacobi a (untwist a b) (untwist_multiplicative a b ha) x y z
  simp only [twist_untwist] at h
  apply a.injective
  apply a.injective
  rw [← h, hj x y z, map_zero, map_zero]

end HomEuler
\end{LeanCode}

\LeanListing{lst:reconstruction}{\texttt{HomEuler/Reconstruction.lean}}
\begin{LeanCode}
import HomEuler.Euler

/-! Recovery of multiplication for homogeneous elements. The cancellation
hypothesis is stated explicitly so that polynomial shifts over nonreduced
bases can use this theorem as well. -/

namespace HomEuler
namespace EulerData

variable {k A B : Type*} [Field k] [CharZero k]
  [CommRing A] [Algebra k A] [CommRing B] [Algebra k B]

variable (D : EulerData k A) (D' : EulerData k B) (F : A →ₗ[k] B)

theorem map_mul_of_ne_weight {m n : ℕ} {x y : A}
    (hbr : ∀ x y, F (D.bracket x y) = D'.bracket (F x) (F y))
    (hx : D.HasWeight m x) (hy : D.HasWeight n y)
    (hx' : D'.HasWeight m (F x)) (hy' : D'.HasWeight n (F y))
    (hmn : m ≠ n) : F (x * y) = F x * F y := by
  have hnm : n ≠ m := Ne.symm hmn
  have hcast : (n : k) ≠ (m : k) := by exact_mod_cast hnm
  have hc : (n : k) - (m : k) ≠ 0 := sub_ne_zero.mpr hcast
  have h := hbr x y
  rw [D.bracket_homogeneous hx hy, D'.bracket_homogeneous hx' hy', map_smul] at h
  have hh := congrArg (fun v : B => ((n : k) - (m : k))⁻¹ • v) h
  simpa only [smul_smul, inv_mul_cancel₀ hc, one_smul] using hh

theorem map_mul_of_equal_weight {m : ℕ} {x y u : A}
    (hbr : ∀ x y, F (D.bracket x y) = D'.bracket (F x) (F y))
    (hweight : ∀ {n : ℕ} {x : A}, D.HasWeight n x → D'.HasWeight n (F x))
    (hm : 0 < m)
    (hx : D.HasWeight m x) (hy : D.HasWeight m y)
    (hu : D.HasWeight (3 * m) u)
    (hcancel : Function.Injective (fun z : B => z * F u)) :
    F (x * y) = F x * F y := by
  have mul_ne {i j : ℕ} {v w : A}
      (hv : D.HasWeight i v) (hw : D.HasWeight j w) (hij : i ≠ j) :
      F (v * w) = F v * F w :=
    D.map_mul_of_ne_weight D' F hbr hv hw (hweight hv) (hweight hw) hij
  apply hcancel
  calc
    F (x * y) * F u = F ((x * y) * u) := (mul_ne (D.weight_mul hx hy) hu (by omega)).symm
    _ = F (x * (y * u)) := by rw [mul_assoc]
    _ = F x * F (y * u) := mul_ne hx (D.weight_mul hy hu) (by omega)
    _ = (F x * F y) * F u := by rw [mul_ne hy hu (by omega), mul_assoc]

theorem map_mul_of_positive_weights {m n : ℕ} {x y : A}
    (hbr : ∀ x y, F (D.bracket x y) = D'.bracket (F x) (F y))
    (hweight : ∀ {j : ℕ} {z : A}, D.HasWeight j z → D'.HasWeight j (F z))
    (anchors : ∀ (j : ℕ) (v : A), 0 < j → D.HasWeight j v → v ≠ 0 →
      ∃ u : A, D.HasWeight (3 * j) u ∧ Function.Injective (fun z : B => z * F u))
    (hm : 0 < m) (hx : D.HasWeight m x) (hy : D.HasWeight n y) :
    F (x * y) = F x * F y := by
  by_cases h : m = n
  · subst n
    by_cases hz : x = 0
    · simp [hz]
    · obtain ⟨u, hu, hcancel⟩ := anchors m x hm hx hz
      exact D.map_mul_of_equal_weight D' F hbr hweight hm hx hy hu hcancel
  · exact D.map_mul_of_ne_weight D' F hbr hx hy (hweight hx) (hweight hy) h

theorem map_mul_scalar_left (hunit : F 1 = 1) (c : k) (x : A) :
    F (algebraMap k A c * x) = F (algebraMap k A c) * F x := by
  have hscalar : F (algebraMap k A c) = algebraMap k B c := by
    calc
      F (algebraMap k A c) = F (c • (1 : A)) := by simp [Algebra.smul_def]
      _ = algebraMap k B c := by rw [map_smul, hunit, Algebra.smul_def, mul_one]
  calc
    F (algebraMap k A c * x) = F (c • x) := by rw [Algebra.smul_def]
    _ = c • F x := by rw [map_smul]
    _ = F (algebraMap k A c) * F x := by rw [hscalar, Algebra.smul_def]

theorem weight_from_mark (hunit : F 1 = 1)
    (hone : D.op 1 = 0) (hone' : D'.op 1 = 0)
    (hbr : ∀ x y, F (D.bracket x y) = D'.bracket (F x) (F y))
    {n : ℕ} {x : A} (hx : D.HasWeight n x) :
    D'.HasWeight n (F x) := by
  have h := hbr 1 x
  simp only [bracket, hone, hunit, hone', one_mul, mul_zero, sub_zero] at h
  change D.op x = (n : k) • x at hx
  change D'.op (F x) = (n : k) • F x
  rw [← h, hx, map_smul]

private theorem map_mul_list_sum_left (xs : List A) (y : A)
    (h : ∀ x ∈ xs, F (x * y) = F x * F y) :
    F (xs.sum * y) = F xs.sum * F y := by
  induction xs with
  | nil => simp
  | cons x xs ih =>
    simp only [List.sum_cons, add_mul, map_add]
    rw [h x (by simp), ih (fun a ha => h a (by simp [ha]))]

theorem map_mul_of_homogeneous_sums
    (hbr : ∀ x y, F (D.bracket x y) = D'.bracket (F x) (F y))
    (hweight : ∀ {j : ℕ} {z : A}, D.HasWeight j z → D'.HasWeight j (F z))
    (anchors : ∀ (j : ℕ) (v : A), 0 < j → D.HasWeight j v → v ≠ 0 →
      ∃ u : A, D.HasWeight (3 * j) u ∧ Function.Injective (fun z : B => z * F u))
    (hzero : ∀ x : A, D.HasWeight 0 x → ∀ y : A, F (x * y) = F x * F y)
    (hsum : ∀ x : A, ∃ xs : List A, xs.sum = x ∧
      ∀ y ∈ xs, ∃ j : ℕ, D.HasWeight j y)
    (x y : A) : F (x * y) = F x * F y := by
  obtain ⟨xs, hx, hxs⟩ := hsum x
  obtain ⟨ys, hy, hys⟩ := hsum y
  rw [← hx, ← hy]
  apply map_mul_list_sum_left F
  intro a ha
  rw [mul_comm a ys.sum, mul_comm (F a) (F ys.sum)]
  apply map_mul_list_sum_left F
  intro b hb
  obtain ⟨m, hm⟩ := hys b hb
  obtain ⟨n, hn⟩ := hxs a ha
  cases m with
  | zero => exact hzero b hm a
  | succ m =>
    exact D.map_mul_of_positive_weights D' F hbr hweight anchors (Nat.succ_pos m) hm hn

end EulerData
end HomEuler
\end{LeanCode}

\LeanListing{lst:equations}{\texttt{HomEuler/Equations.lean}}
\begin{LeanCode}
import HomEuler.Euler

/-! Iterated, normalized brackets on words. Linear combinations of words
can then be compared by cancellation in the coefficient algebra. -/

open scoped BigOperators

namespace HomEuler
namespace EulerData

variable {k A : Type*} [Field k] [CharZero k] [CommRing A] [Algebra k A]

def wordProduct : List (ℕ × A) → A
  | [] => 1
  | (_, x) :: xs => x * wordProduct xs

def anchoredWord (D : EulerData k A) (n : ℕ) (u : A) :
    List (ℕ × A) → A
  | [] => u
  | (d, x) :: xs =>
      anchoredWord D (n + d) (((n : k) - (d : k))⁻¹ • D.bracket x u) xs

theorem anchoredWord_eq (D : EulerData k A) (xs : List (ℕ × A))
    {n : ℕ} {u : A} (hu : D.HasWeight n u)
    (hx : ∀ p ∈ xs, D.HasWeight p.1 p.2 ∧ p.1 < n) :
    anchoredWord D n u xs = u * wordProduct xs := by
  induction xs generalizing n u with
  | nil => simp [anchoredWord, wordProduct]
  | cons p ps ih =>
    rcases p with ⟨d, x⟩
    have hxhead := hx (d, x) (by simp)
    have hn : n ≠ d := Ne.symm (ne_of_lt hxhead.2)
    have hcast : (n : k) ≠ (d : k) := by exact_mod_cast hn
    have hc : (n : k) - (d : k) ≠ 0 := sub_ne_zero.mpr hcast
    have hstep : ((n : k) - (d : k))⁻¹ • D.bracket x u = x * u := by
      rw [D.bracket_homogeneous hxhead.1 hu, smul_smul, inv_mul_cancel₀ hc, one_smul]
    change anchoredWord D (n + d)
      (((n : k) - (d : k))⁻¹ • D.bracket x u) ps =
        u * (x * wordProduct ps)
    rw [hstep]
    have hw : D.HasWeight (n + d) (x * u) := by
      simpa only [Nat.add_comm d n] using D.weight_mul hxhead.1 hu
    have ht : ∀ p ∈ ps, D.HasWeight p.1 p.2 ∧ p.1 < n + d := by
      intro p hp
      have h := hx p (by simp [hp])
      exact ⟨h.1, by omega⟩
    rw [ih hw ht]
    ring

theorem anchored_zero_iff {u f : A}
    (hinj : Function.Injective (fun a : A => a * u)) : f * u = 0 ↔ f = 0 := by
  constructor
  · intro h
    apply hinj
    simpa using h
  · intro h
    simp [h]

theorem anchoredSum_eq {ι : Type*} (D : EulerData k A) (s : Finset ι)
    (c : ι → k) (words : ι → List (ℕ × A)) {n : ℕ} {u : A}
    (hu : D.HasWeight n u)
    (hwords : ∀ i ∈ s, ∀ p ∈ words i, D.HasWeight p.1 p.2 ∧ p.1 < n) :
    (∑ i in s, c i • anchoredWord D n u (words i)) =
      (∑ i in s, c i • wordProduct (words i)) * u := by
  rw [Finset.sum_mul]
  apply Finset.sum_congr rfl
  intro i hi
  rw [anchoredWord_eq D (words i) hu (hwords i hi)]
  simp only [Algebra.smul_def]
  ring

theorem anchoredSum_zero_iff {ι : Type*} (D : EulerData k A) (s : Finset ι)
    (c : ι → k) (words : ι → List (ℕ × A)) {n : ℕ} {u : A}
    (hu : D.HasWeight n u)
    (hwords : ∀ i ∈ s, ∀ p ∈ words i, D.HasWeight p.1 p.2 ∧ p.1 < n)
    (hinj : Function.Injective (fun a : A => a * u)) :
    (∑ i in s, c i • anchoredWord D n u (words i)) = 0 ↔
      (∑ i in s, c i • wordProduct (words i)) = 0 := by
  rw [anchoredSum_eq D s c words hu hwords]
  exact anchored_zero_iff hinj

end EulerData
end HomEuler
\end{LeanCode}

\LeanListing{lst:root}{\texttt{HomEuler.lean}}
\begin{LeanCode}
import HomEuler.Twist
import HomEuler.Reconstruction
import HomEuler.Equations
\end{LeanCode}

\LeanListing{lst:audit}{\texttt{HomEuler/Audit.lean}}
\begin{LeanCode}
import HomEuler

#print axioms HomEuler.EulerData.bracket_jacobi
#print axioms HomEuler.twist_homJacobi
#print axioms HomEuler.untwist_jacobi
#print axioms HomEuler.EulerData.weight_from_mark
#print axioms HomEuler.EulerData.map_mul_of_equal_weight
#print axioms HomEuler.EulerData.map_mul_of_homogeneous_sums
#print axioms HomEuler.EulerData.anchoredWord_eq
#print axioms HomEuler.EulerData.anchoredSum_zero_iff
\end{LeanCode}

\end{document}